\documentclass[11pt,a4paper]{article}
\usepackage[T1]{fontenc}
\usepackage{lmodern,amsmath,amssymb,amsthm,booktabs,microtype}
\usepackage[left=25mm,right=25mm,top=25mm,bottom=25mm,headheight=15pt,headsep=13pt]{geometry}
\usepackage{xcolor,fancyhdr}
\definecolor{link}{HTML}{075D66}
\usepackage[colorlinks=true,citecolor=link,linkcolor=link,urlcolor=link,
 pdftitle={Approximation gains of abc-triples, diagonal inequalities and Belyi maps},
 pdfauthor={Karsten M\"uller and Ingo Alth\"ofer},pdfsubject={December 2026}]{hyperref}
\usepackage{bookmark}
\newtheorem{theorem}{Theorem}[section]
\newtheorem{proposition}[theorem]{Proposition}
\newtheorem{corollary}[theorem]{Corollary}
\newtheorem{lemma}[theorem]{Lemma}
\theoremstyle{definition}
\newtheorem{example}[theorem]{Example}
\theoremstyle{remark}
\newtheorem{remark}[theorem]{Remark}
\numberwithin{equation}{section}
\DeclareMathOperator{\rad}{rad}
\DeclareMathOperator{\rrad}{rrad}
\DeclareMathOperator{\qu}{qu}
\DeclareMathOperator{\tow}{tow}
\DeclareMathOperator{\Hol}{Hol}
\DeclareMathOperator{\Br}{Br}
\newcommand{\Ga}{G_a}
\newcommand{\Gp}{G_p}
\newcommand{\QQ}{\mathbb Q}
\newcommand{\CC}{\mathbb C}
\newcommand{\ZZ}{\mathbb Z}
\newcommand{\PP}{\mathbb P}
\newcommand{\E}{\textup{(E)}}
\newcommand{\dd}{d_{\ast}}
\newcommand{\wt}{\mathcal W}
\newcommand{\ph}{\varphi}
\newcommand{\dih}{D_4}

\title{\vspace{-1.1cm}\bfseries Approximation gains of $abc$-triples\\[4pt]
\large Diagonal inequalities, Belyi maps and monodromy}
\author{Karsten M\"uller \and Ingo Alth\"ofer}
\date{16 December 2026}

\begin{document}
\maketitle
\vspace{-1em}
\begin{abstract}
For de Weger's real approximation gain we reduce the conjecture
$G_a<3/2$ to weighted diagonal inequalities. Any violation would give a continued fraction
convergent to an irrational binomial root of the form $(a/b)^{1/d}$, $d\ge4$.
An example of degree twelve shows why a coefficient height bound
cannot replace the weight. We leave the pointwise conjecture unresolved.

We construct triples realizing every limiting gain in $[1/3,1]$.
The $abc$ estimate specified below excludes larger limits and gives
a formula for the limiting gain along convergents to an irrational
point above $1$ on a fixed rational Belyi map. The formula determines
the eventual minimizing degree when the minimum is unique and yields
towers with limiting gain $2/3$. Independently of $abc$, we compute
the monodromy of powers of Belyi maps, including a degree-eight
example with group of order $64$.
\end{abstract}

\section{The gain and the two threshold questions}\label{sec:setup}

Let $A+B=C$ with $1\le A<B<C$ and $\gcd(A,B)=1$. We allow all such
triples, including those of quality at most one. For each integer $d\ge2$ write
\[
 B=b_dx_d^d,\qquad C=a_dy_d^d,
\]
where $a_d,b_d$ are $d$th-power-free. This determines all four positive
integers uniquely. Following de Weger \cite[Definitions 3 and 4]{deWeger}, put
\begin{equation}\label{eq:def}
 R_d=\rrad_d(A,B,C)=A a_db_dx_dy_d,\qquad R=\min_{d\ge2}R_d.
\end{equation}
Write $N=\rad(ABC)$, where $\rad(n)=\prod_{\ell\mid n}\ell$ over primes.
The two real gains decompose the quality as
\[
 \Ga=\frac{\log C}{\log R},\qquad \Gp=\frac{\log R}{\log N},
 \qquad \qu=\frac{\log C}{\log N}=\Ga\Gp .
\]
M\"uller and Taktikos \cite[Conjecture 5.5]{MT} ask whether
$\Ga<3/2$ and $\Gp<3$ for every triple. Our pointwise question concerns
the first inequality. The asymptotic formulation of Laniewski and
M\"uller \cite[\S5, (A)]{LM}, with the minimizing rule \eqref{eq:def},
asks whether $\Ga\le3/2+\varepsilon$ for all sufficiently large $C$,
for each $\varepsilon>0$. A single exceptional triple would settle the
pointwise question negatively while leaving the asymptotic bound intact.

\paragraph{Overview.}
Sections~\ref{sec:diagonal} and~\ref{sec:binomial} treat the reduction
and the role of the coefficient weight. After elementary estimates
in Section~\ref{sec:maps}, Theorem~\ref{thm:passport} converts the
ramification data of a Belyi map into a finite minimization problem.
Sections~\ref{sec:examples} and~\ref{sec:towers} apply it to the Pell
and tower families. Section~\ref{sec:groups} computes their monodromy.

We single out the external input used for the asymptotic results.
Write $\tow_0(t)=t$ and $\tow_{j+1}(t)=2^{\tow_j(t)}$. Theorem~A of
the 11 December 2026 preprint \cite{ABC} gives, for every $\delta>0$,
\begin{equation*}\tag{E}\label{eq:E}
 C\le\max\{K_\delta,N^{1+\delta}\},\qquad
 K_\delta=\tow_6\bigl(10^{15}(1+\lceil1/\delta\rceil)\bigr).
\end{equation*}
We indicate where we use \E. For the limiting arguments alone the
usual asymptotic $abc$ inequality suffices, since all we need there is
$N\ge C^{1-o(1)}$ as $C\to\infty$.

\subsection{Extraction at a prime}

For a prime $\ell$ let $v_\ell$ denote its valuation. Set
\[
 F_d(j)=\lfloor j/d\rfloor+(j\bmod d)\qquad (j\ge0).
\]
The following identities also fix the conventions at the smallest triples.

\begin{lemma}\label{lem:extraction}
With $j_\ell=v_\ell(BC)$ we have
\begin{align}
 R_d&=A\prod_{\ell\mid BC}\ell^{F_d(j_\ell)}
    =A(BC)^{1/d}(a_db_d)^{1-1/d},\label{eq:extract}\\
 N&\le A\rad(BC)\le R\le R_d\le ABC. \label{eq:sandwich}
\end{align}
A minimum occurs for $2\le d\le\max(2,\max_{\ell\mid BC}j_\ell)$.
In particular $\Ga\le\qu$ and $\Ga\le\log C/\log A$ when $A>1$.
\end{lemma}

\begin{proof}
Writing $j=kd+r$ with $0\le r<d$ replaces $\ell^j$ by $\ell^{k+r}$.
This gives \eqref{eq:extract}, as in \cite[(7.1)]{LM}.
For $j\ge1$ we have $1\le F_d(j)\le j$. Above the largest valuation
every value is $ABC$. If $BC$ is squarefree every $d$ gives that value.
\end{proof}

Comparing the exponents prime by prime tests divisibility.
For the numerical order the exact test is
\begin{equation}\label{eq:criterion}
 R_{d'}\ge R_d
 \quad\Longleftrightarrow\quad
 \sum_{\ell\mid BC}\bigl(F_{d'}(j_\ell)-F_d(j_\ell)\bigr)\log\ell\ge0 .
\end{equation}
A loss at one prime can be offset by a saving at another, as in
Table~\ref{tab:pell}. Also, $R_d\ge A(BC)^{1/d}$ bounds an individual
degree. The right side varies with $d$.

\begin{example}[Reyssat's triple]\label{ex:reyssat}
For $(A,B,C)=(2,3^{10}\cdot109,23^5)$ the exponent pairs at $3,23$
for $d=2,3,4,5$ are $(5,3),(4,3),(4,2),(2,1)$. For $d>5$ the
exponent at $23$ is $5$. Thus the minimum is unique at $d=5$ and
\[
 N=15\,042,\quad R=45\,126,\quad
 (\qu,\Ga,\Gp)\simeq(1.62991,1.46283,1.11422).
\]
See also \cite[Table 1]{deWeger} and \cite[\S5]{MT}.
\end{example}

\begin{corollary}[The exceptional range, using \E]\label{cor:range}
For $C>\tow_6(4\cdot10^{15})$ we have $\Ga\le4/3$.
The global maximum of $\Ga$ is attained. The pointwise conjecture for
$\Ga$ is equivalent to checking $R^3>C^2$ through this cutoff, inclusive.
\end{corollary}

\begin{proof}
Use $\delta=1/3$ in \E\ and $\Ga\le\qu$. Example~\ref{ex:reyssat}
gives $\Ga>4/3$ already at $C=6\,436\,343$. Only finitely many
triples lie below or at the cutoff. The integer comparison follows
by taking logarithms.
\end{proof}

The cutoff is far beyond a feasible enumeration. We make no claim
to have checked this finite range. More generally, if
$C\le M_\eta N^{1+\eta}$ for a fixed $0<\eta<T-1$, then
\[
 \Ga>T\quad\Longrightarrow\quad
 N<M_\eta^{1/(T-1-\eta)},\qquad C<M_\eta^{T/(T-1-\eta)}.
\]
Indeed $N^T\le R^T<C$. An effective multiplier gives an effective
cutoff. In contrast, the estimate
$\log C\ll N^{1/3}(\log N)^3$ of Stewart and Yu \cite{SY}
gives only the variable upper bound $\Ga\ll N^{1/3}(\log N)^2$
by direct substitution.

\subsection{The set of limiting gains}\label{sec:spectrum}

\begin{theorem}\label{thm:spectrum}
Every real number in $[1/3,1]$ is a limit of approximation gains
along triples with $C\to\infty$. Assuming \E, these are all the limits.
\end{theorem}

\begin{proof}
Fix an integer $k\ge1$ and $0\le\theta\le1$. For large $X$ choose a
power of two $h\ge2$ with $h\asymp_k X^\theta$ and $h\le X/(4k)$.
There are odd integers $y\in[X,2X]$ for which $x=y-h$ and $y$ are
both squarefree. Indeed there are $X/2+O(1)$ odd candidates, and
at most
\[
 2X\sum_{\substack{j\ge3\\j\ {\rm odd}}}j^{-2}+O(\sqrt X)
   =(\pi^2/4-2)X+O(\sqrt X)
\]
are lost by excluding odd square divisors of $x$ or $y$.
The coefficient is less than $1/2$. Also $(x,y)=1$ since $x,y$
are odd and $h$ is a power of two.

Take $B=x^k$, $C=y^k$, $A=C-B$. Bernoulli's inequality gives
$B/C\ge1-kh/y\ge3/4$. We have $R=Axy$ by
\eqref{eq:sandwich} and extraction at $d=k$ if $k\ge2$.
For $k=1$ the same conclusion follows from squarefreeness.
Since $A\asymp_k hX^{k-1}$, the resulting limits fill
\[
 \left\{\frac{k}{k+1+\theta}:0\le\theta\le1\right\}
    =\left[\frac{k}{k+2},\frac{k}{k+1}\right].
\]
Consecutive intervals overlap or touch. Their union is $[1/3,1)$,
and a diagonal choice with $k\to\infty$ gives $1$. Finally $R<C^3$
gives $\Ga>1/3$, while \E\ for every $\delta>0$ gives
$\limsup_{C\to\infty}\Ga\le1$.
\end{proof}

\section{An exact diagonal reduction}\label{sec:diagonal}

Write $T=3/2+\varepsilon$ with $\varepsilon\ge0$, and put
\[
 \lambda=T^{-1}=\frac23-\kappa,\qquad
 \kappa=\frac{4\varepsilon}{9+6\varepsilon}.
\]
The following reduction and all its restrictions are independent of \E.

\begin{theorem}\label{thm:diagonal}
For every $C_0\ge3$ the following statements are equivalent.
\begin{enumerate}
\item[\rm (H)] Every triple with $C\ge C_0$ satisfies $\Ga\le T$.
\item[\rm (D)] For every $d\ge2$ and all positive integers $a,b,x,y$ with
$a,b$ $d$th-power-free, $\gcd(bx,ay)=1$ and
$C=\max(bx^d,ay^d)\ge C_0$, one has
\begin{equation}\label{eq:D}
       |bx^d-ay^d|\,abxy\ \ge\ C^\lambda .
\end{equation}
\end{enumerate}
One may restrict \textup{(D)} to $d\ge4$, $abxy<C^\lambda$ and
$C/2<bx^d<ay^d=C$. For $\varepsilon=0$, \textup{(H)} is equivalent
to $\Ga<3/2$ throughout the specified range.
\end{theorem}

\begin{proof}
First suppose the two diagonal inputs have minimum $L$ and maximum $C$.
They are coprime, so they cannot be equal for $C\ge3$.
If $L\le C/2$, then $abxy\ge2$ and $(C-L)abxy\ge C$.
Otherwise $(C-L,L,C)$ is an ordered triple in our convention. Its
$R_d$ is exactly $(C-L)abxy$, since the residual factors are
$d$th-power-free. This proves \textup{(H)} $\Rightarrow$ \textup{(D)}.
Conversely apply \textup{(D)} to the presentation at any degree
minimizing $R_d$ for a given triple.

It remains to exclude degrees two and three even for small $C$.
By $B>C/2$ and $C\ge3$,
\[
 R_2\ge\sqrt{BC}>C/\sqrt2>C^{2/3}.
\]
For $d=3$ we have $R_3^3=A^3BC(a_3b_3)^2$.
Here $A^3(a_3b_3)^2\ge2$, since the only alternative would give
two positive cubes differing by one. Hence $R_3^3>C^2$.
The remaining restrictions follow by symmetry and $|bx^d-ay^d|\ge1$.
Finally a prime divisor of $B$ divides $R$ and is coprime to $C$,
so $R^3=C^2$ is impossible.
\end{proof}

\begin{proposition}[Necessary conditions for a violation]\label{prop:shape}
Suppose \eqref{eq:D} fails, with $B=bx^d<C=ay^d$ and $A=C-B$.
Then $d\ge4$, $y\ge2$ and
\begin{equation}\label{eq:shape}
 A(ab)^{1-1/d}<2^{1/d} C^{\lambda-2/d},
 \qquad ab<2^{1/(d-1)} C^{(d\lambda-2)/(d-1)}.
\end{equation}
The number $\alpha=(a/b)^{1/d}$ is irrational, and $x/y$ is a
continued fraction convergent to $\alpha$ satisfying
\begin{equation}\label{eq:sharpapprox}
 0<\alpha-\frac{x}{y}
 <\frac{2^{1+1/d}}{d}\, a^{-(d-2)/d} b^{-1}
                  C^{\lambda-1-2/d}
 <y^{-2-d/3-\kappa d}.
\end{equation}
\end{proposition}

\begin{proof}
Apply \eqref{eq:extract} and $BC>C^2/2$ to $R_d<C^\lambda$.
This gives \eqref{eq:shape}. If $y=1$ then $a=C$ and $R_d\ge C$.
If $\alpha$ is rational, coprimality and power-freeness force $a=b=1$.
Then $A=y^d-x^d\ge y^{d-1}$, so again $R_d\ge C$.

Put $z=A/C<1/2$. Integrating the derivative of $(1-z)^{1/d}$ gives
\begin{equation}\label{eq:root}
 \frac{\alpha z}{d}\le
 \alpha-\frac xy=\alpha\bigl(1-(1-z)^{1/d}\bigr)
 \le\frac{2\alpha z}{d}.
\end{equation}
Insert \eqref{eq:shape}, then use $C=ay^d$ and $2^{1+1/d}<d$.
This proves \eqref{eq:sharpapprox}. Its right side is below
$1/(2y^2)$ for $y\ge2$ and $d\ge4$. Legendre's criterion gives the
convergent assertion.
\end{proof}

For instance, in degree four we must have
$A<2^{1/4}C^{1/6-\kappa}$. The bound on $ab$ in
\eqref{eq:shape} is a necessary condition for a violation.
Unrestricted diagonal inputs can have $x=y=1$ and $a,b$ distinct
comparable primes, in which case $ab\asymp C^2$.
The factor $\alpha/d$ in \eqref{eq:root} also explains why the
exponent of $A/C$ alone does not measure the approximation uniformly
in $a,b,d$.

\subsection{An effective restriction on the degree}

\begin{proposition}\label{prop:bombieri}
Let $L_0=4900\cdot4^4$. Every violation in
Proposition~\ref{prop:shape} satisfies
\[
 d\le \exp(L_0)\log(2ab).
\]
Consequently only finitely many violations with bounded $ab$ are
possible, even for $\varepsilon=0$. This conclusion uses no form of $abc$.
\end{proposition}

\begin{proof}
Use the absolute logarithmic Weil height $h$ and put
\[
 \xi=(b/a)^{1/d}x/y=(B/C)^{1/d},\qquad h(\xi)=(\log C)/d.
\]
We have $0<1-\xi\le A/C<C^{-1/3}$. Suppose first that
$h(\xi)\ge L_0$ and $d\ge e^{1600}\log\max(a,b)$.
Apply Bombieri's theorem \cite[Theorem 1, pp.~65--66]{Bombieri}
over $\QQ$ with parameter $1/4$, root $(b/a)^{1/d}$ and rational
multiplier $x/y$. Its two size conditions hold since
$\log H(b/a)=\log\max(a,b)$ and $\log(4H(\xi))\ge L_0$,
where $H=\exp h$. It gives
\[
 1-\xi\ge(2H(\xi))^{-d/4}
        =2^{-d/4}C^{-1/4}> C^{-1/3},
\]
the last inequality following from $h(\xi)>3\log 2$.
Thus in this height range $d< e^{1600}\log\max(a,b)$.

If $h(\xi)<L_0$, then $x,y\le C^{1/d}<e^{L_0}$.
Since $(x,y)=1$ and $y\ge2$, $x\ne y$. The mean value theorem gives
$|\log(x/y)|\ge1/\max(x,y)>e^{-L_0}$. On the other hand
$d|\log(x/y)|\le\log(2ab)$ by $1/2<B/C<1$.
This proves the stated degree bound.

Bounded $ab$ now leaves only finitely many choices of $(a,b,d)$.
For each one, \eqref{eq:sharpapprox} contradicts Roth's theorem
\cite{Roth} for all sufficiently large $y$. This last finiteness
argument is ineffective.
\end{proof}

Two further restrictions are immediate. If $A\ge C^{2/3}$, then
$R\ge A$ excludes a violation. If all prime divisors of $ABC$ lie
in a fixed finite set $S$, the $S$-unit equation $A/C+B/C=1$ gives
effective finiteness \cite[Ch.~6]{deWegerBook}. This leaves a finite
check for the pointwise inequality.

\section{Fixed binomials and varying coefficients}\label{sec:binomial}

Fix coprime positive $d$th-power-free $a,b$ and $d\ge2$. Suppose
$B=bx^d<C=ay^d$, $A=C-B<B$ and $\gcd(B,C)=1$.
As $y\to\infty$ we have $x\asymp y$, with constants depending on
$a,b,d$. If
\[
 |\alpha-x/y|=y^{-\mu+o(1)},\qquad \alpha=(a/b)^{1/d},
\]
then \eqref{eq:root} gives $A=y^{d-\mu+o(1)}$. If in addition
$R=A(xy)^{1+o(1)}$, we obtain
\begin{equation}\label{eq:fixed}
              \Ga\longrightarrow\frac{d}{d-\mu+2}.
\end{equation}
In particular, if $xy$ is squarefree and coprime to $ab$, then
\[
 A\rad(ab)xy\le R\le Aabxy.
\]
If $A,a,b$ are squarefree as well, $R=N$, $\Gp=1$ and $\Ga=\qu$.

\paragraph{What Roth's theorem gives.}
For a fixed algebraic irrational $\alpha$, Roth gives
$|\alpha-x/y|\gg_{\alpha,\delta}y^{-2-\delta}$ for each $\delta>0$.
Along convergents the reverse bound $|\alpha-x/y|<y^{-2}$ gives
$\mu=2$. For arbitrary reduced approximants only the upper restriction
$\mu\le2$ follows. For a rational root one has instead the elementary
separation bound $\gg_\alpha 1/y$ for distinct fractions.

For $d\ge3$ these facts and $R\ge A$ give
$\limsup\Ga\le d/(d-2)$ in the irrational case. This is at most
$3/2$ for $d\ge6$. If $d$ minimizes, then $R=Aabxy$ already,
so $\limsup\Ga\le1$ for every fixed $d\ge2$. An effective estimate
$|\alpha-x/y|\gg y^{-\mu_0}$ with $\mu_0<d$ similarly gives
$d/(d-\mu_0)$ as a limsup bound, or $d/(d-\mu_0+2)$ when
$R\gg Axy$. For algebraic degree $n\ge3$ Fel'dman
\cite{Feldman} gives an effective exponent smaller than $n$.
One must use the actual degree $n\le d$. An exponent below $d$
alone need not give the threshold $3/2$.

\begin{example}[A squarefree family with limit $12/19$]\label{ex:cubic}
Take $d=3$, $a=2$, $b=1$. For each large odd prime $y$, choose
an odd squarefree integer $x$ in
\[
 \bigl[\,\sqrt[3]{2}\,y-2y^{3/4},\ \sqrt[3]{2}\,y-y^{3/4}\,\bigr].
\]
Of the $y^{3/4}/2+O(1)$ odd candidates, at most
$y^{3/4}\sum_{j\ge3}j^{-2}+O(\sqrt y)$ are lost to odd squares.
The sum is below $1/2$, so such $x$ exist. For large $y$,
$y<x<2y$ and $(x,2y)=1$. Thus
\[
 A=2y^3-x^3\asymp y^{11/4},\qquad
 R=2Axy,\qquad \Ga\longrightarrow 12/19.
\]
Here $x/y\to\sqrt[3]{2}$ with $\mu=1/4$.
\end{example}

\subsection{How much squarefreeness suffices?}

\begin{proposition}\label{prop:radical}
For fixed $a,b,d$ as above set $T_0=xy$. The implication
\[
 \rad(T_0)\gg T_0^{1-\rho}\quad\Longrightarrow\quad R\asymp A T_0
\]
holds for $0\le\rho\le(d-1)/(2d-1)$. For every larger $\rho$
it fails in general, even with $a=2$ and $b=1$.
\end{proposition}

\begin{proof}
The upper bound follows from $R_d$. For $k\le d$ we have
$R_k/A\ge(BC)^{1/d}\ge T_0$. For $k>d$ and $j\ge1$,
\[
 F_k(dj)\ge2d-1-(d-1)j .
\]
There is equality for $j=1$ and the right side is at most one
for $j\ge2$. Apply this outside the fixed primes of $ab$.
At those omitted primes the right side is at most $d$, so they
cost at most a fixed factor. It follows that
\[
 \frac{R_k}{A}\gg_{a,b,d}
 \frac{\rad(T_0)^{2d-1}}{T_0^{d-1}}
 \gg T_0^{d-(2d-1)\rho}\ge T_0 .
\]

For sharpness take $\max(0,1-2\rho)<\theta<1/(2d-1)$.
Choose distinct odd primes $r,u\asymp X^\theta$ and
$s,v\asymp X^{(1-\theta)/2}$ with
$1<rs^2/(uv^2)<2^{1/d}$. This is possible by the prime number
theorem, using small fixed relative intervals about
$2^{1/(2d)}X^\theta,X^\theta,X^{(1-\theta)/2},X^{(1-\theta)/2}$,
respectively. Put $x=rs^2$, $y=uv^2$ and $B=x^d$, $C=2y^d$.
Then $B<C<2B$ and $T_0\asymp X^2$. But
\[
 \rad(T_0)=rusv\asymp T_0^{(1+\theta)/2}\gg T_0^{1-\rho},\qquad
 \frac{R_{2d}}A=2(ru)^d sv
 \asymp T_0^{1/2+(d-1/2)\theta}=o(T_0).\qedhere
\]
\end{proof}

\subsection{The coefficient weight in rational approximation}

For clarity we give a direct consequence of \E\ without any
squarefreeness or minimizing assumption. Fix $d\ge2$ and let $a,b,x,y$ be positive
integers, $x/y$ reduced, $x/y\ne\alpha=(a/b)^{1/d}$. Divide
$bx^d,ay^d$ by $g=\gcd(bx^d,ay^d)$ and let $C$ be the larger
quotient and $\Delta$ their positive difference. For $C>K_\delta$,
put $\sigma=1/(1+\delta)$. The radical of the associated triple
is at most $\Delta abxy$, so
\[
 C^\sigma\le\Delta abxy,\qquad
 \frac{\Delta}{C}
 =1-\left(\frac{\min(\alpha,x/y)}{\max(\alpha,x/y)}\right)^d
 \le\frac{d|\alpha-x/y|}{x/y}.
\]
Consequently
\begin{equation}\label{eq:effective}
 |\alpha-x/y|\ge\frac{C^{\sigma-1}}{d\,ab\,y^2}.
\end{equation}
For fixed coprime $a,b$, valuations give $g\mid ab$, and
$C\asymp_{a,b,d}y^d$ near $\alpha$. Thus \eqref{eq:effective}
gives an effective exponent $2+d\delta/(1+\delta)$ for fixed data.

For comparison, an effective bound \textup{(H)} in
Theorem~\ref{thm:diagonal} also gives an exponent for each
fixed root. When $x/y$ is sufficiently close to $\alpha$ the
difference $\Delta$ is the smallest entry. After division by $g$,
the maximal $d$th-power bases are at least $x/g,y/g$ respectively,
by valuations. By \eqref{eq:extract},
\[
 C^\lambda\le R\le R_d
 \le \Delta abxy\,g^{2d-4}\ll_{a,b,d}\Delta xy .
\]
The same calculation gives exponent
$2+d(1-\lambda)=2+d/3+\kappa d$.
The dependence on the coefficients matters in both arguments.

\begin{proposition}[Moving roots of degree twelve]\label{prop:moving}
There are infinitely many coprime fractions $x/y$ and coprime
twelfth-power-free integers $a,b$ with $\gcd(bx,ay)=1$, $ab<y^6$,
and $[\QQ((a/b)^{1/12}):\QQ]=12$ such that
\[
 x/y\to1,\qquad x/y-(a/b)^{1/12}\sim439\,296\,y^{-7}.
\]
In particular a lower bound with exponent $2+d/3=6$ and a positive
constant and starting denominator independent of $a,b$ fails in the
window $ab\le y^{2d/3-2}$.
\end{proposition}

\begin{proof}
Set $d=12$, $x=y-4$ and
\[
 a=y^3-30y^2+336y-1456,\qquad b=y^3+18y^2+144y+528.
\]
Multiplication gives
\[
 ab=y^6-12y^5+O(y^4),\qquad
 bx^{12}-ay^{12}=5\,271\,552\,y^8+O(y^7).
\]
Divide the second relation by $b\,y^{12}$ and use the derivative
of the twelfth power at $1$.

Take $y\equiv-1\pmod M$, where $M=6006\cdot401^2$.
The resultant of $a,b$ as polynomials in $y$ is
$2^{20}\cdot7\cdot11^2\cdot13^2$. The values
$a(-1)=-1823$, $b(-1)=401$ are coprime to $6006$.
Also $a(4)=-528$, $b(0)=528$ and $y$ is odd.
These identities give $\gcd(bx,ay)=1$. The prime $401$ divides
$b$ exactly once, so $aZ^{12}-b$ is Eisenstein at $401$.
Taking the reciprocal root gives the asserted degree.

Both cubics have discriminant $-2^8\cdot3^5\cdot7$. For a prime
$\ell\nmid M$ at most six residue classes modulo $\ell^{12}$
are excluded by $\ell^{12}\mid ab$, by simple root lifting.
Among $1\le y\le X$ in our progression, at most
\[
 \frac X M\sum_{j\ge5}6j^{-12}+O(X^{1/4})
\]
are lost, since $\ell^{12}$ must divide one of two nonzero
integers of size $O(X^3)$. The primes of $M$ cause no exclusions.
The displayed sum is less than one, giving infinitely many choices.
\end{proof}

Here $|bx^{12}-ay^{12}|abxy\asymp y^{16}$ and $C\asymp y^{15}$.
Hence \eqref{eq:D} holds with room to spare despite the small error.

\section{Triples from rational maps}\label{sec:maps}

Let $f=U/V\in\QQ(z)$ have degree $D\ge1$, where $U,V$ now denote
relatively prime integral binary forms of degree $D$, evaluated at a
primitive pair $(p,q)$, $q>0$. We exclude zeros of $UV(V-U)$.
Divide $|U|,|V|,|V-U|$ by $g_0=\gcd(U,V)$ and sort the three
positive integers in increasing order. The largest is the sum of the
other two. We omit the degenerate triple $(1,1,2)$.
This rule is unchanged by simultaneous scaling of the forms or
by permuting the target values $0,1,\infty$.

\begin{lemma}[Height and local order]\label{lem:height}
Let $\alpha$ be a finite real point above $1$ of ramification
index $r$, and suppose
\[
 |p/q-\alpha|=q^{-\tau+o(1)},\qquad \tau>0,\qquad q\to\infty .
\]
Then, with $\nu=r\tau$,
\begin{equation}\label{eq:heights}
 B\asymp C\asymp q^D,\qquad A=q^{D-\nu+o(1)},\qquad \nu\le D.
\end{equation}
If $|p/q-\alpha|\asymp q^{-\tau}$, one has $A\asymp q^{D-\nu}$.
\end{lemma}

\begin{proof}
The homogeneous resultant of $U,V$ is nonzero and bounds $g_0$.
Indeed the resultant identities give multiples of $p^{2D-1}$ and
$q^{2D-1}$ by this resultant in the ideal generated by the two
values. Use $(p,q)=1$. Both $U(\alpha,1)$ and $V(\alpha,1)$ are
nonzero. Thus the two large entries come from $U,V$, and
$|1-f(p/q)|\asymp|p/q-\alpha|^r$ gives the assertion for their
difference. Finally $A\ge1$ forces $\nu\le D$.
\end{proof}

A Belyi map has all its branch values in $\{0,1,\infty\}$.
For a composition, local indices multiply and
\begin{equation}\label{eq:branch}
 \Br(g\circ h)=\Br(g)\cup g(\Br(h)).
\end{equation}
Throughout, $H^t$ means the function $z\mapsto H(z)^t$.
The group-theoretic reason for considering these powers is given in
Section~\ref{sec:groups}.

\begin{theorem}[Cyclic outer map]\label{thm:cyclic}
Let $f=\mu\circ H^t$ be Belyi with $H\in\QQ(z)$ of degree $s\ge1$,
$\mu\in\mathrm{PGL}_2(\QQ)$ and $t\ge2$. Suppose $\alpha$ in
Lemma~\ref{lem:height} is simple. Then $D=st$, $\nu=\tau$, and
\[
 R\le R_t\ll_f A q^{2s},\qquad
 \liminf_{q\to\infty}\Ga\ge\frac{D}{D-\nu+2s}.
\]
For $\nu<D$ one also has
$\limsup_{q\to\infty}\Ga\le D/(D-\nu)$.
The constants refer to the fixed presentation of the map.
\end{theorem}

\begin{proof}
Write $\mu(w)=(aw+b)/(cw+d)$ with integral coefficients and
$\Delta=ad-bc\ne0$. At $H(p/q)=P/Q$ in lowest terms the relevant
integers are $aP^t+bQ^t$, $cP^t+dQ^t$ and their difference.
The first two have gcd dividing $|\Delta|$ by taking linear
combinations. By \eqref{eq:branch}, $\mu(0),\mu(\infty)$ are
distinct members of $\{0,1,\infty\}$. All points in either of those
two fibers have index divisible by $t$. Simplicity above $1$
therefore forces $\{\mu(0),\mu(\infty)\}=\{0,\infty\}$.
Thus $\mu$ is a scaling or a scaling followed by inversion.

In particular $H(\alpha)$ is finite and nonzero. The resultant
argument for $H$ gives $|P|,|Q|\asymp q^s$.
After reduction the two large entries are fixed multiples of
$|P|^t,|Q|^t$ divided by a bounded common factor, in some order.
Their $t$th-power-free parts are bounded, since only primes dividing
the coefficients or $\Delta$ need occur in these parts.
Now use \eqref{eq:extract}, \eqref{eq:heights} and $R\ge A$.
\end{proof}

\begin{remark}[Order of the limits]\label{rem:movingmap}
At $\nu=D$ the upper quotient has no meaning. For $f(z)=z^2/2$
and convergents to $\sqrt2$, one has $D=\nu=2$ and $A=1$.
For a sequence of fixed maps, take the height liminf and limsup
for each map first. Both tend to one as $D\to\infty$ if
$\nu=o(D)$ and $s=o(D)$.

A simultaneous limit can give a different answer. For integers
$q\to\infty$ let
\[
 f_q(z)=\frac{q-1}{q}(z+1-1/q)^{2q},\qquad
 \alpha_q=1/q+(q/(q-1))^{1/(2q)}-1.
\]
These are Belyi maps with $s=2$, $t=q$ and
$|\alpha_q-1/q|\asymp q^{-2}$. Yet the input $1/q$ gives
$(1,q-1,q)$. For infinitely many $q$, both $q-1$ and $q$ are
squarefree. Indeed take $q\equiv2\pmod4$ and exclude the two
classes modulo $\ell^2$ for every odd prime $\ell$. Up to $X$ the
loss is at most $(X/4)\sum_{j\ge3}2j^{-2}+O(\sqrt X)$.
Along these inputs $\Ga\to1/2$.
\end{remark}

\section{A formula in terms of the passport}\label{sec:passport}

The \emph{passport} of a Belyi map is the ordered list of the
partitions of its degree given by the ramification indices above
$0,1,\infty$. Write $e_P$ for the index of a geometric point $P$,
including $e_P=1$ at an unramified point. For our ordering near
the fiber of $1$, define
\begin{equation}\label{eq:weight}
 \wt_d(f)=\sum_{P\in f^{-1}(\{0,\infty\})} F_d(e_P),\qquad
 \wt(f)=\min_{d\ge2}\wt_d(f).
\end{equation}
Every point in the two fibers occurs once in this sum.
The total of its indices is $2D$. For $d$ greater than every index
in these fibers, $\wt_d=2D$.

\begin{theorem}[Passport formula, using \E]\label{thm:passport}
Fix a Belyi map $f\in\QQ(z)$ of degree $D$ and a finite real
irrational point $\alpha$ above $1$ with index $r$.
Let $p/q$ run through primitive approximants with
\begin{equation}\label{eq:approx2}
                 |p/q-\alpha|=q^{-2+o(1)},\qquad q\to\infty .
\end{equation}
Then $\log_q N=D+o(1)$ and, uniformly for all integers $d\ge2$,
\begin{equation}\label{eq:allweights}
            \log_q R_d=D-2r+\wt_d(f)+o(1).
\end{equation}
Consequently
\begin{equation}\label{eq:passport}
 \lim\Ga=\frac D{D-2r+\wt(f)},\qquad
 \lim\Gp=\frac{D-2r+\wt(f)}D,\qquad \lim\qu=1 .
\end{equation}
For all sufficiently large $q$, every minimizing degree for the
triple minimizes \eqref{eq:weight}. In particular a unique minimum
of \eqref{eq:weight} predicts the eventual unique degree.
\end{theorem}

\begin{proof}
Factor the three binary forms $U,V,V-U$ over $\QQ$ into distinct
primitive irreducible homogeneous forms $P_i$ with multiplicities
$m_i$, keeping the nonzero integer contents separate. Let
$n_i=\deg P_i$, and let $I$ index the factors of $U,V$.
The three forms have disjoint zero sets on $\PP^1$.
Each $P_i$ gives $n_i$ geometric points of index $m_i$.
Riemann--Hurwitz and the Belyi condition give
\begin{equation}\label{eq:RH}
 \sum_i n_i m_i=3D,\qquad
 \sum_i n_i(m_i-1)=2D-2,\qquad
 \sum_i n_i=D+2.
\end{equation}
This count includes a possible factor vanishing at infinity.
It is the ramification count underlying the use of Belyi maps in
$abc$ arguments, as in Elkies \cite{Elkies}.

Put $Z_i=|P_i(p,q)|$ and $Z=\prod_i Z_i$. Exactly one factor,
say $P_0$ of $V-U$, vanishes at $(\alpha,1)$. It has a simple
zero there by separability, and $m_0=r$. Thus
\[
 Z_0=q^{n_0-2+o(1)},\qquad Z_i\asymp q^{n_i}\ (i\ne0),\qquad
 Z=q^{D+o(1)}.
\]
By Lemma~\ref{lem:height}, $C\asymp q^D$ and
$A=q^{D-2r+o(1)}$. If $c_0$ is the product of the absolute
contents, then
\[
 q^{D-o(1)}\le N\le\rad(c_0)\rad(Z)\le\rad(c_0)Z .
\]
Only the first inequality uses \E. It follows that
$\log_q N=D+o(1)$ and $Z/\rad(Z)=q^{o(1)}$.

Call a prime bad if it divides $c_0$ or the resultant of $U,V$,
or occurs at least twice in $Z$. The part of $Z$ supported on
bad primes, with full multiplicity, is at most
\[
 \rad\bigl(|c_0\operatorname{Res}(U,V)|\bigr)
             \bigl(Z/\rad(Z)\bigr)^2=q^{o(1)},
\]
since $j\le2(j-1)$ for $j\ge2$.
Every remaining prime of $Z$ occurs once in exactly one $Z_i$.
For $i\in I$ its exponent in $BC$ is $m_i$ and for $i\notin I$
it is zero. The bad part of $BC$ is also $q^{o(1)}$, as all
$m_i$ are bounded by the fixed degree. Since $F_d(j)\le j$ for
every $d$, removing that part costs $o(1)$ on the logarithmic scale
uniformly in $d$. We obtain
\[
 \log_q(R_d/A)
 =\sum_{i\in I}F_d(m_i)\log_q Z_i+o(1)
 =\sum_{i\in I} n_i F_d(m_i)+o(1)=\wt_d(f)+o(1).
\]
This proves \eqref{eq:allweights}. The integer weights have a gap
of at least one between distinct values, so uniformity permits
minimization and proves the assertion about degrees. Taking ratios
gives \eqref{eq:passport}.
\end{proof}

\begin{corollary}\label{cor:equality}
Under the hypotheses of Theorem~\ref{thm:passport}, the limiting
gain $\Ga$ is at most one. It equals one precisely when both of the
following conditions hold.
\begin{enumerate}
\item All indices above $0$ and $\infty$ are in $\{1,d\}$ for one
common integer $d\ge2$.
\item The total ramification $\sum_{P\in f^{-1}(1)}(e_P-1)$ is $2(r-1)$.
\end{enumerate}
\end{corollary}

\begin{proof}
By \eqref{eq:RH} the number of distinct points above $0,\infty$ is
$2+\sum_{f(P)=1}(e_P-1)\ge2r$, since $\alpha$ has at least two
conjugates. Each point contributes at least one to every weight,
and $F_d(j)=1$ for positive $j$ exactly when $j=1$ or $j=d$.
Thus $\wt(f)\ge2r$ with equality as asserted.
\end{proof}

Every sequence of continued fraction convergents of $\alpha$ satisfies
\eqref{eq:approx2} by Roth and the elementary convergent bound.
For example $f(z)=(b/a)z^d$ with irrational $\alpha=(a/b)^{1/d}$
has weights $2F_k(d)$ at degree $k$. The unique minimum is two at
$k=d$. Thus, using \E, all sufficiently late convergents have
minimizing degree $d$ and gain tending to one, even after cancellation
of common factors in $bp^d,aq^d$. In fact $R=R_d\asymp Apq$ there.
The upper bound follows from bounded cancellation as in
Section~\ref{sec:binomial}, and the lower bound follows from
$R_d\ge A(BC)^{1/d}$.

\section{Quadratic covers and the Pell family}\label{sec:examples}

Let $\ph(z)=4z(1-z)$ and $f_m(z)=\ph(z)^m$, $m\ge2$.
The degree is $2m$ and the passport, in order $0,1,\infty$, is
\[
           (m,m)\ ;\ (2,1^{2m-2})\ ;\ (2m).
\]
Here and below superscripts on parts of a partition denote repetition.
Indeed $0,1$ are the simple zeros of $\ph$, the only finite critical
point is $1/2$ with value $1$, and the pole is double. The power map
adds ramification over $0,\infty$.

The point $1/2$ is a double root of $f_m(z)=1$ for every $m$.
The real simple roots exist exactly when $m$ is even, in which case
they are $\alpha_\pm=(1\pm\sqrt2)/2$, given by $\ph(z)=-1$.
For their convergents $|\alpha_\pm-p/q|\asymp q^{-2}$ by the
quadratic norm bound. Theorem~\ref{thm:cyclic} therefore gives
\[
 \frac{m}{m+1}\le\liminf\Ga\le\limsup\Ga\le\frac{m}{m-1}.
\]
The same bounds hold at the double point for the special inputs
$p=(q\pm1)/2$ with $q$ odd and tending to infinity. In fact
$4p(q-p)=q^2-1$ for either sign. Here the distance is $1/(2q)$,
and the two coprime powers $(q^2-1)^m,q^{2m}$ have difference
$\asymp_m q^{2m-2}$. Apply $A\le R\le R_m$ directly.

For even $m$ and the irrational points the passport formula
gives more. The weights $2F_d(m)+F_d(2m)$ have unique minimum
$4$ at $d=m$. For $d<m$ use $F_d(j)\ge j/d$ and for $d>m$
use $F_d(m)=m$. Thus \E\ implies
\begin{equation}\label{eq:phi}
          \dd=m\ \text{eventually},\qquad \Ga\to\frac{m}{m+1},
\end{equation}
where $\dd$ denotes a minimizing degree. For even $m$ and each Pell
denominator $q$ below, the two inputs $(q\pm1)/(2q)$ near the
double point give the same triple as the corresponding Pell input.

\subsection{A negative Pell equation}

Take the positive solutions
\[
 w+q\sqrt2=(1+\sqrt2)^{2j+1},\qquad j\ge1,\qquad
 p=(w+q)/2 .
\]
Then $w,q$ are odd and coprime, $(p,q)=1$, and
\begin{equation}\label{eq:pell}
 w=2p-q,\qquad w^2-2q^2=-1,\qquad 4p(p-q)=q^2-1 .
\end{equation}
In particular $\alpha_+-p/q=1/(2q(\sqrt2 q+w))<1/(2q^2)$, so
these fractions are convergents. The other convergents need not
satisfy \eqref{eq:pell}. For instance $5/4$ gives $w^2-2q^2=4$.
When $m=2$, $f_2(p/q)=(1-q^{-2})^2$ and the triple is
\[
                  (A,B,C)=\bigl(w^2,(q^2-1)^2,q^4\bigr).
\]

\begin{table}[htbp]
\centering
\small
\renewcommand{\arraystretch}{1.13}
\begin{tabular*}{\linewidth}{@{}r@{\extracolsep{\fill}}rrrrrr@{}}
\toprule
$p/q$ & $w$ & $\dd$ & $R$ & $\qu$ & $\Ga$ & $\Gp$\\
\midrule
$6/5$&7&4&$17\,640$&1.20397&0.65840&1.82864\\
$35/29$&41&2&$1\,187\,525\,640$&1.08378&0.64461&1.68130\\
$204/169$&239&8&$4\,732\,009\,313\,850$&1.26494&0.70308&1.79915\\
$1189/985$&1393&2&$1\,826\,613\,685\,651\,599\,600$&1.06707&0.65568&1.62743\\
$6930/5741$&8119&2&$71\,606\,963\,382\,253\,402\,922\,280$&1.06583&0.65789&1.62008\\
$40391/33461$&47321&4&$197\,933\,178\,236\,822\,892\,633\,970\,200$&1.12722&0.68823&1.63785\\
\bottomrule
\end{tabular*}
\caption{The first six inputs in \eqref{eq:pell} for $m=2$.
The minima are unique. The last three columns are rounded to five
decimal places.}\label{tab:pell}
\end{table}

In Table~\ref{tab:pell} the fraction $6/5$ has squarefree numerator
and denominator, yet the triple $(49,576,625)$
has $R_2=29\,400$ and $R_4=17\,640$. The exponent at $3$ increases
from one to two, while the full product decreases.
Conversely $9\mid6930$ but $\dd=2$ in that row. Thus squarefreeness
of the input pair does not decide the minimizing degree.
By \eqref{eq:phi}, using \E, eventually $R=R_2=A(q^2-1)q^2$ on
this branch. In particular $R/(Apq)\asymp q^2$. The size
$R\asymp Apq$ for fixed binomial convergents at the end of
Section~\ref{sec:passport} is specific to that family.

\section{Composite towers and two different height limits}\label{sec:towers}

Set
\[
 \psi(w)=1-(1-w^2)^2=w^2(2-w^2),\qquad
 \Psi(z)=\psi(\ph(z)).
\]
The passports of $\psi$ and $\Psi$ are respectively
\begin{equation}\label{eq:passports}
 \begin{array}{c|ccc}
        &0&1&\infty\\ \hline
 \psi &(2,1,1)&(2,2)&(4)\\
 \Psi &(2,2,1^4)&(4,2,2)&(8).
 \end{array}
\end{equation}
Indeed $\psi$ has a double zero at $0$, simple zeros at
$\pm\sqrt2$ and two double points above $1$. For the second row use
\[
 1-\Psi(z)=(2z-1)^4(1+\ph(z))^2.
\]
There are two double zeros at $0,1$ and four simple zeros above
$\ph(z)=\pm\sqrt2$. All ramification is accounted for by
\eqref{eq:branch}.

\subsection{The range of the elementary estimate}

Write $g=P/Q$ with coprime $P,Q\in\ZZ[z]$ and
$e=\max(\deg P,\deg Q)\ge1$. Put $f=(\psi\circ g)^m$,
$m\ge1$, so $D=4em$.
By \eqref{eq:branch}, $f$ is Belyi precisely when
\[
 \psi(\Br(g))\subseteq\{0,\infty\}\cup\{\zeta:\zeta^m=1\}.
\]
The following identities hold for arbitrary $g$. Homogenize $P,Q$
to the common degree $e$ and denote their values by $\widetilde P,
\widetilde Q$. Put
\[
 S=\widetilde P^2(2\widetilde Q^2-\widetilde P^2),\qquad
 U=S^m,\quad V=\widetilde Q^{4m}.
\]
Before cancellation one has
\begin{equation}\label{eq:divisor}
 (\widetilde Q^2-\widetilde P^2)^2
 =\widetilde Q^4-S\mid V-U.
\end{equation}
For $g=\ph$ the divisor is $(2p-q)^4(4p^2-4pq-q^2)^2$.
Near a fixed finite point above $1$ the reduced large entries are
absolute $m$th powers, since their common divisor before reduction
is itself an $m$th power. For $m\ge2$ this gives
$R_m=A(BC)^{1/m}$. For $m=1$ use $R\le ABC$.
With $\nu$ as in Lemma~\ref{lem:height} and $0<\nu<D$ it follows that
\begin{equation}\label{eq:towerbound}
 \frac{D}{D-\nu+8e}\le\liminf_{q\to\infty}\Ga
 \le\limsup_{q\to\infty}\Ga\le\frac{D}{D-\nu}.
\end{equation}
Both extreme bounds tend to one when $m\to\infty$ and $\nu=o(D)$.
For fixed $m$ and $e\to\infty$, the lower bound instead tends to
$m/(m+2)$ when $\nu=o(D)$.

\subsection{The degree-eight example}

For $g=\ph$, $m=1$ and $p/q=35/29$, \eqref{eq:divisor} gives
\[
 \begin{aligned}
 A&=41^4=2\,825\,761,\\
 B&=705\,600\cdot708\,962
   =2^7\cdot3^2\cdot5^2\cdot7^2\cdot113\cdot3137,\\
 C&=29^8=500\,246\,412\,961.
 \end{aligned}
\]
By \eqref{eq:extract} the minimum is unique at $\dd=7$. We obtain
\[
 R=18\,575\,177\,764\,929\,556\,050,\qquad
 (\qu,\Ga,\Gp)\simeq(1.06871,0.60715,1.76020).
\]

\begin{proposition}[Powers of the degree-eight map, using \E]\label{prop:psi}
For convergents to either $\alpha_\pm$ and the map $\Psi^m$ the
eventual minimizing degrees and limits are
\[
\begin{array}{c|ccc}
 &m=1&m=2&m\ge3\\ \hline
 \dd&8&4&m\\
 \wt&9&14&16\\
 \lim\Ga&8/13&8/13&2m/(2m+3).
\end{array}
\]
\end{proposition}
\begin{proof}
The distinguished index is $r=2$, and the two relevant fibers in
\eqref{eq:passports} give
\[
        \wt_d=2F_d(2m)+4F_d(m)+F_d(8m).
\]
For $2\le d<m$ this is at least $16m/d>16$. At $d=m\ge2$
it is $16$. For $m<d<2m$ the first and last terms together are
at least $4+5$, so the weight exceeds $4m+6$, its value at $2m$.
For $d>2m$ the minimum is $8m+1$, uniquely at $8m$.
Comparing these values proves the table by Theorem~\ref{thm:passport}.
\end{proof}

\subsection{Increasing the inner degree}

\begin{theorem}[A family of towers, using \E]\label{thm:tower}
Fix $e\ge1$ and even $m\ge2$. Consider
\[
 f_{e,m}(z)=\psi(z^e)^m,\qquad
 \beta_e=(1+\sqrt2)^{1/(2e)}.
\]
Along convergents to $\beta_e$ the eventual minimizing degree and
the limiting gain are
\begin{equation}\label{eq:towerlimit}
 (\dd,\lim\Ga)=
 \begin{cases}
 (4e,\,8e/(12e+1)),&m=2,\\
 (m,\,4em/(4em-2+8e)),&m\ge4 .
 \end{cases}
\end{equation}
In particular, first taking the height limit and then letting
$e\to\infty$ gives $2/3$ for $m=2$ and $m/(m+2)$ for even $m\ge4$.
\end{theorem}

\begin{proof}
The map is Belyi by \eqref{eq:branch}.
We have $\psi(\beta_e^e)=-1$ and the point is simple above $1$
for $f_{e,m}$. It is irrational since its $2e$th power is irrational.
The zero at $0$ has order $2em$, the other $2e$ zeros have order
$m$, and the unique pole has order $4em$. Hence
\[
 \wt_d=F_d(2em)+F_d(4em)+2eF_d(m).
\]
At $d=m$ the weight is $8e$, and at smaller $d$ it is strictly
larger by $F_d(j)\ge j/d$. For $d>m$ the last term is $2em$.
The sum of the first two is at least three, with equality only at
$d=2em$. Indeed one of the two terms must be one, and $d=4em$
makes the other $2em>2$. Thus the competing minimum is $2em+3$.
Now apply Theorem~\ref{thm:passport} with $r=1$.
\end{proof}

In the second line of \eqref{eq:towerlimit} the elementary lower
bound in \eqref{eq:towerbound} is attained with $\nu=2$.
These examples distinguish growth of the outer power from growth
of the total degree.

\subsection{Two limits at a rational double point}

The order $\nu=2$ of the relative difference can also arise from
$r=2$ and $\tau=1$. The next example explains the approximation
hypothesis in Theorem~\ref{thm:passport}.

\begin{proposition}[Two subsequences, using \E]\label{prop:two}
Fix $e\ge1$. At inputs $u/v=1-1/v$ the map $f_{e,2}$ has
$A\asymp v^{8e-2}$. Nevertheless
\[
 \begin{array}{c|cc}
     & v=2^k & u=3^{2k}\\ \hline
 \text{eventual }\dd&4e&8e\\
 \lim_{k\to\infty}\Ga&8e/(12e+1)&16e/(24e-1).
 \end{array}
\]
\end{proposition}

\begin{proof}
In both sequences $u$ is odd and $v=u+1$. Write
$L=2v^{2e}-u^{2e}$. The three integers $u,v,L$ are pairwise
coprime. For large $v$,
\[
 B=u^{4e}L^2,\quad C=v^{8e},\qquad
 A=(v^{2e}-u^{2e})^2(v^{4e}+u^{2e}L).
\]
Thus $A\asymp v^{8e-2}$ and $\rad(A)\ll v^{6e-1}$.
By \E, $\rad(uvL)\ge v^{2e+1-o(1)}$. In the first sequence
$\rad(v)=2$, so the product of primes occurring exactly once in
$u$ is $v^{1-o(1)}$ and the corresponding product for $L$ is
$v^{2e-o(1)}$. This follows from
$\prod_{\ell\parallel n}\ell\ge\rad(n)^2/n$.
In the second sequence $\rad(u)=3$ gives the same conclusions
for $v$ and $L$.

At $d=2$, $\log_v(R_2/A)=8e+o(1)$. For $d>2$ the contribution
of $L^2$ is $4e+o(1)$ on this scale, uniformly in $d$.
In the first sequence the remaining cost is at least
$F_d(4e)+8e/d-o(1)$. At $d=4e$ it is $3+o(1)$ by direct
extraction. For $d<4e$ the lower bound is at least $4-o(1)$,
and for $d>4e$ the first term alone is $4e$.
In the second sequence the corresponding bound is
$F_d(8e)+4e/d-o(1)$. At $d=8e$ the cost is $3/2+o(1)$ since
$u$ is a square. All other $d>2$ cost at least $2-o(1)$
in these two factors. Adding $\log_v A=8e-2+o(1)$ proves the result.
\end{proof}

\section{Monodromy of powers and composite covers}\label{sec:groups}

All results in this section are independent of \E.
Write $G(H)$ for the geometric monodromy group of a rational map
$H$, acting on a generic fiber. Equivalently, it is the Galois group
of the normal closure of $\CC(z)/\CC(H(z))$ in its action on the
sheets. We use $K\wr L=K^n\rtimes L$ in the imprimitive action
when $L$ acts on $n$ letters.

\subsection{Blocks and cyclic quotients}

For a composition $g\circ H$ the fibers of $H$ partition the
sheets into blocks. Label them by continuation along paths from
a chosen intermediate point. Continuation around a loop permutes
the blocks by $G(g)$ and, after identification by the paths,
acts within each by $G(H)$. This gives
\begin{equation}\label{eq:wreath}
                   G(g\circ H)\le G(H)\wr G(g).
\end{equation}
The action of the setwise stabilizer of one block on that block is
all of $G(H)$. Indeed loops on the intermediate sphere giving its
monodromy can avoid the finitely many additional preimages of
branch values of the composite, and then project to such loops
on the target.

A transitive permutation group containing a transposition admits
a useful test for blocks. Form a graph with one edge for each
conjugate of the transposition. The normal closure is the product
of the full symmetric groups on the connected components, since
edge transpositions along a spanning tree generate each factor.
The components are permuted transitively. Thus either the group
is the full symmetric group or the components give a nontrivial
system of blocks.

\begin{proposition}\label{prop:normal}
If a degree-$D$ rational map has a system of $t\ge2$ blocks with
regular cyclic action on the blocks, then over $\CC$ it is
$\mu\circ H^t$ with $\deg H=D/t$ and $\mu$ a M\"obius map.
Conversely such a representation gives this action.
For a rational Belyi map defined over $\QQ$, the representation
can be chosen over $\QQ$.
\end{proposition}

\begin{proof}
The block system gives an intermediate field. By L\"uroth's theorem
it is rational, and the outer map of degree $t$ is a cyclic Galois
cover because the block action is regular. A generator of its deck
group on the intermediate line is conjugate to multiplication by a
primitive $t$th root of unity. The invariant field is generated by
the $t$th power of that coordinate, proving the representation.
The converse follows from the power map on the intermediate line.

In the Belyi case the images of $0,\infty$ under $\mu$ are two
distinct rational values by \eqref{eq:branch}. Send them to $0,\infty$
by a rational target transformation. Every zero and pole of the
resulting rational function has multiplicity divisible by $t$.
Factorization over $\QQ$ gives $cH_0^t$ with
$c\in\QQ^\times$, $H_0\in\QQ(z)$. Absorb $c$ into the outer map.
\end{proof}

For a general inner map $H$, a sufficient condition for equality
in $G(H^t)\le G(H)\wr C_t$ is the following. Suppose a branch value
$\beta\ne0,\infty$ is the only branch value in its orbit under
multiplication by $t$th roots of unity, and its inertia normally
generates $G(H)$. Inertia at $\beta^t$ then acts on just one block.
Conjugation by the block stabilizer gives a full copy of $G(H)$
supported there. Block transitivity gives all other copies.
For a Belyi inner map we can identify the subgroup even when
normal generation fails.

\subsection{An exact formula for the outer power}

\begin{theorem}\label{thm:group}
Let $H$ be a Belyi map, and choose standard branch permutations
$x,y$ about $0,1$ generating $G=G(H)$. Let $J$ be the normal
closure of $y$ in $G$ and let $c=[G:J]$. For every $m\ge1$ there is
a labeling of the sheets for which
\begin{equation}\label{eq:group}
 G(H^m)=J^m\langle S\rangle,\qquad
 S=(x,1,\ldots,1)\rho,\qquad
 |G(H^m)|=mc\,|J|^m ,
\end{equation}
where $\rho$ rotates the $m$ blocks. The index in $G\wr C_m$
is $c^{m-1}$.
\end{theorem}

\begin{proof}
Take a base point in $(0,1)$ and its positive real $m$th root
on the intermediate line. A positive loop about zero rotates the
$m$ roots. Transport the labeling of the first block along its
successive lifts. The only possible change of labels is on returning
to the first block, where the accumulated lift is a positive loop
about zero. This gives $S$ and $S^m=(x,\ldots,x)$.
A loop around $1$ approached along the real interval lifts to a
loop about $1$ in the first block. The other lifts encircle regular
points of $H$, so the second generator is $(y,1,\ldots,1)$.

Conjugating this generator by powers of $S^m$ gives all
$x^j yx^{-j}$ in the first block. These generate $J$, since the
subgroup they generate contains $y$ and is normalized by $x$ and
$y$. Conjugate by $S$ to obtain $J$ independently in every block.
Modulo $J^m$ only $S$ remains. A power of $S$ in $J^m$ must have
exponent divisible by $m$, and the image of $x$ generates the
cyclic quotient $G/J$ of order $c$. Hence the remaining quotient
has order $mc$.
\end{proof}

\subsection{The geometric and arithmetic groups of the quadratic family}

\begin{proposition}\label{prop:arithmetic}
For $m\ge2$, $G(f_m)=C_2\wr C_m$ has order $2^m m$ and is
metabelian. Its deck group is generated by $z\mapsto1-z$.
Over $\QQ(Y)$ the splitting field of $f_m(z)=Y$ has constant
field $\QQ(\zeta_m)$ and group
\[
  (C_2)^m\rtimes\Hol(C_m),\qquad
  \Hol(C_m)=C_m\rtimes(\ZZ/m\ZZ)^\times .
\]
This group has order $2^m m\phi_{\rm E}(m)$, with $\phi_{\rm E}$
Euler's totient, and derived length three for $m\ge3$.
\end{proposition}

\begin{proof}
Inertia at $1$ generates $G(\ph)=C_2$, so
Theorem~\ref{thm:group} gives the geometric group. A deck
transformation $\sigma$ must satisfy $\ph(\sigma(z))=\zeta\ph(z)$
for some $\zeta^m=1$. The unique pole forces $\sigma$ to be affine.
It permutes the zeros $0,1$, giving the two asserted transformations.

Choose $w^m=Y$ and a primitive $m$th root $\zeta_m$. The roots are
\[
 \frac{1\pm\sqrt{1-\zeta_m^j w}}2,\qquad 0\le j<m .
\]
Their images under $\ph$ recover $w$ and all its rotations, hence
also $\zeta_m$. Over $\QQ(\zeta_m)(w)$ the $m$ radicands have
independent square classes, as seen at their distinct simple zeros.
This remains true over $\CC(w)$. The splitting field therefore
has degree $2^m m$ over $\QQ(\zeta_m)(Y)$ even after extending
constants to $\CC$, so there are no additional constants.
Translations $w\mapsto\zeta_m^j w$ and cyclotomic automorphisms
lift by permuting the chosen square roots according to the affine
action on the indices. These lifts split the extension by the
independent sign changes.

In additive notation the derived subgroup of $\Hol(C_m)$ is
$\gcd(2,m)C_m$, generated by translations by $(u-1)j$ for units
$u$ modulo $m$. Use $u=-1$ and, for even $m$, the oddness of
every unit. The derived subgroup of the full group also contains
the augmentation subspace of $\mathbf F_2^m$, generated by
$e_j+e_{j+1}$ with cyclic indices. Translation by two moves
$e_0+e_1$ for $m\ge3$. Thus the first derived subgroup is
nonabelian. The second lies in the abelian sign group since the
affine group is metabelian.
\end{proof}

\subsection{The exact index-two subgroup in degree eight}

\begin{theorem}\label{thm:64}
Let $\dih$ denote the dihedral group of order eight.
Then $G(\psi)=\dih$ and $G(\Psi)$ is the subgroup of order $64$
in $C_2^4\rtimes\dih$ for which the parity of the four flips
equals the sign induced on the two pairs of opposite roots of
$\psi(w)=Y$. Moreover, for $m\ge1$,
\begin{equation}\label{eq:orders}
        |G(\psi^m)|=2m\,4^m,\qquad |G(\Psi^m)|=2m\,32^m .
\end{equation}
\end{theorem}

\begin{proof}
The two quadratic maps in $\psi(w)=w^2(2-w^2)$ embed its group
in $C_2\wr C_2=\dih$. The passport gives a 4-cycle and a
transposition. Since the cyclic subgroup generated by the 4-cycle
contains no transposition, the order is eight.

Label the four roots of $\psi(w)=Y$ by $a,-a,b,-b$ with
$a^2=1+\sqrt{1-Y}$, $b^2=1-\sqrt{1-Y}$.
Each root gives a block of two sheets of $\Psi$. On the four
blocks inertia about zero interchanges $b,-b$ and fixes the other
two. Inertia about one exchanges the two opposite pairs.
Write $x,y$ for the corresponding inertia on the eight sheets.
By \eqref{eq:passports} their signs are $+1,-1$ respectively.
A permutation of whole two-sheet blocks has even sign, so the
sign on eight sheets is the parity of the flips. It agrees on
both generators with the sign on the two pairs. This proves
containment in the stated index-two subgroup.

The permutation $y$ has type $(4,2,2)$. Its square flips exactly
two blocks, one from each pair, because $y$ exchanges the pairs.
Conjugation by lifts of $\dih$ produces all four cross-pair flip
vectors. They span the even subspace of $\mathbf F_2^4$, of
dimension three, since the four edges form a connected graph.
The projection to $\dih$ is onto, so the group has order
$2^3\cdot8=64$ and containment is equality.

For both maps inertia at zero has order two. Thus the quotient by
the normal closure of inertia at one has order at most two.
The sign on the four roots of $\psi$ detects inertia at zero
and kills inertia at one for both actions. This gives $c=2$
in Theorem~\ref{thm:group}, proving \eqref{eq:orders}.
\end{proof}

For any inner rational map $g$ of degree $e$,
\eqref{eq:wreath} applied to $\psi^m\circ g$ now gives
\[
 |G((\psi\circ g)^m)|\le |G(g)|^{4m}\,2m\,4^m .
\]
For $m\ge2$ the order of the iterated wreath product
$(G(g)\wr\dih)\wr C_m$ is larger by a factor $2^{m-1}$.
The nested blocks have sizes $e$ and $4e$, with $m$ blocks
of the larger size. For $H=\psi$ or $\Psi$ the index of
$G(H^m)$ in $G(H)\wr C_m$ is exactly $2^{m-1}$ by
Theorem~\ref{thm:group}. No equality is asserted for general $g$.

\begin{corollary}\label{cor:generalorder}
For the towers of Theorem~\ref{thm:tower}, now allowing all $e,m\ge1$,
\[
                 |G(f_{e,m})|=2em(4e)^m .
\]
\end{corollary}

\begin{proof}
Put $H_e=\psi(z^e)=1-(1-z^{2e})^2$.
The two blocks correspond to $z^{2e}=1\pm\sqrt{1-Y}$.
Inertia at $0$ rotates one block of $2e$ sheets and fixes the
other pointwise. Inertia at $1$ exchanges the blocks and has order
two, so we may label it as a pure interchange. These permutations
generate $C_{2e}\wr C_2$. Killing the interchange identifies the
two rotations, and the sum of their exponents realizes the resulting
quotient $C_{2e}$. Hence $c=2e$ and $|J|=4e$ in
Theorem~\ref{thm:group}.
\end{proof}

\section{Questions left by the reduction}\label{sec:end}

The pointwise problem asks whether the integer inequality $R^3>C^2$
always holds. By Theorem~\ref{thm:diagonal} and
Proposition~\ref{prop:shape}, a counterexample must give a
convergent to a binomial root with $d\ge4$ satisfying \eqref{eq:shape}
and violating \eqref{eq:D}.
Can these restrictions give a feasible upper bound for the height
of a counterexample, or exclude one directly?

For a fixed Belyi map, Theorem~\ref{thm:passport} identifies the
possible eventual minimizing degrees at irrational points.
When several weights tie, the lower-order prime powers can decide
among them. Which tied degrees occur infinitely often along
convergents? At rational points even the limit can depend on the
sequence, as Proposition~\ref{prop:two} shows. It would also be
useful to determine which of the explicit limits in
Sections~\ref{sec:examples} and~\ref{sec:towers} admit proofs
independent of \E.

\section*{Acknowledgements}
We thank Michael Taktikos for helpful discussions and valuable input during the development of this paper.
OpenAI's ChatGPT assisted with auditing the earlier manuscript,
developing proofs and counterexamples, checking computations and
revising the exposition.

\end{document}